\documentclass[11pt,a4paper,reqno]{amsart}

\usepackage[utf8]{inputenc}
\usepackage[english]{babel}

\usepackage[a4paper,margin=2.5cm]{geometry}

\usepackage{tikz-cd}

\usepackage{xcolor}
\definecolor{pink}{HTML}{FF1493}
\usepackage[colorinlistoftodos]{todonotes}

\usepackage{amsmath}
\usepackage{amsfonts}
\usepackage{amssymb}
\usepackage{amsthm}
\usepackage{mathrsfs}
\usepackage{mathtools}
\usepackage{stmaryrd}

\usepackage{hyperref}
\usepackage[alphabetic]{amsrefs}

\numberwithin{equation}{section}

\DeclareMathOperator{\coker}{coker}
\DeclareMathOperator{\id}{id}

\theoremstyle{plain}
\newtheorem{theo}[equation]{Theorem}
\newtheorem{prop}[equation]{Proposition}
\newtheorem{coro}[equation]{Corollary}
\newtheorem{lemm}[equation]{Lemma}

\theoremstyle{definition}

\newtheorem{defi}[equation]{Definition}
\newtheorem{exam}[equation]{Example}

\theoremstyle{remark}

\title[The Ziegler spectrum of a discrete valuation ring]{The Ziegler spectrum of a discrete valuation ring}

\author[P. S. Ocal]{Pablo S. Ocal}
\address{
    Department of Mathematics, 
    University of British Columbia, 
    Vancouver, BC, Canada 
}
\email{socal@math.ubc.ca}
\address{
    Department of Mathematics, 
    Osaka Metropolitan University, 
    Osaka, Japan 
}
\email{y26177q@omu.ac.jp}

\date{December 2026}



\begin{document}

\begin{abstract}
    In this expository note we describe the Ziegler spectrum of a discrete valuation ring, 
    culminating with its quasi-compactness. 
    We emphasize the interconnection between model theory and representation theory. 
\end{abstract}

\maketitle

\section{Introduction}
\label{sec:introduction}

A relatively common tactic when studying the representation theory of a ring 
(or more generally a reasonably well-behaved category) 
is to construct a topological space that detects modules (or more generally 
subcategories) satisfying certain 
desirable properties. Such spaces are called \emph{spectra}, and their usefulness 
is evidenced by their abundance. 
For example, the atom spectrum classifies Serre subcategories 
of Noetherian Abelian categories~\cite{kanda}, the Balmer spectrum classifies 
radical thick tensor ideals of tensor triangulated categories~\cite{balmer}, 
the Gabriel spectrum classifies localizing subcategories of locally 
Noetherian Grothendieck 
categories~\cite{gabriel}, the triangulated spectrum classifies thick 
subcategories of triangulated categories~\cites{gs,bo}, and most famously, 
the Zariski spectrum classifies radical ideals of a commutative ring~\cite{am}. 
These approaches seek to understand the 
original ring or category of interest by harnessing the topology of its 
associated spectrum. 

This technique was used by Ziegler to tackle questions in logic, most notably 
proving the decidability of the theory of modules over an effectively given 
Dedekind ring~\cite{ziegler}. 
Informally speaking, they showed that given a Dedekind domain, it is possible 
to algorithmically determine whether a first-order statement about linear equations 
holds simultaneously in all of its modules. Beyond 
this application, the topological space constructed by Ziegler neatly organizes 
practical information about the original ring (or algebra). 
For example, the finite-dimensional indecomposable modules 
of a finite-dimensional algebra are 
precisely the isolated points of its Ziegler spectrum~\cite{crawley-boevey-survey}, 
an Artin algebra has finite 
representation type exactly when its Ziegler spectrum is finite~\cite{skowronski}, 
and the definable subcategories of the module category of a ring 
are classified by the Ziegler spectrum of said ring~\cite{ziegler}. 

Ongoing progress employing the Ziegler spectrum is multifaceted, 
and occasionally involves 
its relation with other spectra. For example, the homological spectrum of a tensor 
triangulated category is homeomorphic to a quotient of its Ziegler spectrum~\cite{bw}, 
torsion pairs of finite-dimensional modules of a finite-dimensional algebra are 
classified in terms of closed rigid subsets of the Ziegler spectrum of the 
algebra~\cite{alf}, and moreover its topology determines which points can be 
mutated~\cite{alsv}. 
These recent connections between the Ziegler spectrum and other homological 
concepts have opened new interesting research avenues, 
and this note wishes to provide a friendly entry point to the subject 
for the reader acquainted only with some basic notions of rings and modules. 
To this effect, we compute the Ziegler spectrum of a discrete valuation ring, 
because it is the simplest example showcasing the four types of 
(indecomposable pure-injective) modules 
appearing in the representation theory of tame hereditary 
algebras~\cites{prest0, ringel}: 
finite length, Pr{\"u}fer, adic, and generic. 

We cite utilitarian references, without attempting to be exhaustive. 
Instead, we refer the reader to the bibliography of~\cite{prest}. 

\section{Preliminaries}
\label{sec:preliminaries}

In this section we present the main background notions we will need, 
we refer the reader to~\cite{am}*{\S 2, \S 9, and \S 10} for more details. 

\begin{defi}
    \label{def:dvr}
    A \emph{discrete valuation ring}, denoted $D$, is a principal ideal domain with exactly 
    one non-zero maximal ideal, denoted $D\pi$ for a fixed $\pi \in D$. 
\end{defi}

Equivalently, $D$ is a local ring, a principal ideal domain, and not a field. 
Equivalently, $D$ is a principal ideal domain with a unique non-zero prime ideal. 
In all cases, $D$ is commutative and Noetherian by definition. 
Moreover, all $0 \neq d \in D$ can be written as $d = u \pi^n$ 
for $u \in D$ a unit and $n \in \mathbb{N}$. 
Unless explicitly stated otherwise, 
all modules in this note will be over $D$. 

\begin{exam}
    \label{exam:dvr-modules}
    The following are modules useful for our purposes. 
    \begin{enumerate}
        \item The field of fractions $Q$ of $D$, which coincides with 
            the localization $D\left[\frac{1}{\pi}\right]$. 
        \item The ideals $D\pi^n$ for $n \in \mathbb{N}$. 
        \item The quotients $D/D\pi^n$ for $n \in \mathbb{N}$. 
        \item The ring of power series $D\llbracket{x}\rrbracket$. 
    \end{enumerate}
\end{exam}

The ideals of $D$ form the following descending filtration of $D$, 
\begin{equation}
    \label{eq:filtration-D}
    D = D\pi^0 \supseteq D\pi \supseteq D\pi^2 \supseteq \cdots \supseteq 
    D\pi^n \supseteq \cdots \supseteq 0, 
\end{equation}
which via the following maps 
\begin{equation}
    \label{diag:maps-injective-surjective}
    \begin{tikzcd}[row sep=0.1em]
        \frac{D}{D\pi^n} \arrow[hook]{r}{} & \frac{D}{D\pi^{n+1}} \\ 
        d + D\pi^n \arrow[mapsto]{r}{} & d\pi + D\pi^{n+1} 
    \end{tikzcd}
    \quad 
    \text{and} 
    \quad 
    \begin{tikzcd}[row sep=0.1em]
        \frac{D}{D\pi^n} \arrow[two heads]{r}{} & \frac{D}{D\pi^{n-1}} \\ 
        d + D\pi^n \arrow[mapsto]{r}{} & d + D\pi^{n-1} 
    \end{tikzcd}
\end{equation}
can be assembled into the following sequence of injections 
\begin{equation}
    \label{diag:filtration-injections}
    \begin{tikzcd}
        0 \arrow{r}{} & \frac{D}{D\pi} \arrow[hook]{r}{} & \frac{D}{D\pi^2} \arrow[hook]{r}{} & 
        \cdots \arrow[hook]{r}{} & \frac{D}{D\pi^n} \arrow[hook]{r}{} & \cdots \arrow[hook]{r}{} 
        & \varinjlim_{n \in \mathbb{N}} {\frac{D}{D\pi^n}} 
    \end{tikzcd}
\end{equation}
and the following sequence of surjections 
\begin{equation}
    \label{diag:filtration-surjections}
    \begin{tikzcd}
        \varprojlim_{n \in \mathbb{N}} \frac{D}{D\pi^n} \arrow[two heads]{r}{} &
        \cdots \arrow[two heads]{r}{} & \frac{D}{D\pi^n} \arrow[two heads]{r}{} & 
        \cdots \arrow[two heads]{r}{} & \frac{D}{D\pi^2} \arrow[two heads]{r}{} 
        & \frac{D}{D\pi} \arrow[]{r}{} & 0. 
    \end{tikzcd}
\end{equation}

\begin{defi}
    \label{def:prufer}
    The \emph{Pr{\"u}fer module of $D$}, denoted $D[\pi^{\infty}]$, 
    is the direct limit of $D/D\pi^n$ for $n \in \mathbb{N}$.
    \begin{equation}
        \label{eq:prufer}
        D[\pi^{\infty}] \coloneqq \varinjlim_{n \in \mathbb{N}} {\frac{D}{D\pi^n}} 
    \end{equation}
\end{defi}

\begin{defi}
    \label{def:completion}
    The \emph{$\pi$-adic completion of $D$}, denoted $\widehat{D}$, 
    is the inverse limit of $D/D\pi^n$ for $n \in \mathbb{N}$.
    \begin{equation}
        \label{eq:completion}
        \widehat{D} \coloneqq \varprojlim_{n \in \mathbb{N}} {\frac{D}{D\pi^n}} 
    \end{equation}
\end{defi}

In particular, the elements of $D[\pi^{\infty}]$ are equivalence classes 
$\overline{d + D\pi^n}$, where $d \in D$ and $d + D\pi^n$ 
is identified with $d\pi + D\pi^{n+1}$. 
Similarly, the elements of $\widehat{D}$ are sequences 
$(\sum_{i=0}^{n-1}d_{i}\pi^i + D\pi^n)_{n \in \mathbb{N}}$, where 
$d_n \in D$ for all $n \in \mathbb{N}$. 

Observe that the Pr{\"u}fer module of $D$ fits into the following short exact sequence 
\begin{equation}
    \label{diag:ses-prufer}
    \begin{tikzcd}[row sep=0.1em]
        0 \arrow[]{r}{} & D \arrow[hook]{r}{} & Q \arrow[two heads]{r}{} & 
        D[\pi^{\infty}] \arrow[]{r}{} & 0, \\ 
        {} & d \arrow[mapsto]{r}{} & d/1 & {} & {} \\ 
        {} & {} & d/\pi^n \arrow[mapsto]{r}{} & \overline{d + D\pi^n} & {} 
    \end{tikzcd}
\end{equation}
so in particular $D[\pi^{\infty}] \cong \coker(D \hookrightarrow Q) \cong Q/D 
= \{ 0 \} \cup \{ u/\pi^n + D \mid u \notin D\pi \text{ and } n \in \mathbb{N}_{> 0} \}$. 
Similarly, the $\pi$-adic completion of $D$ fits into the following short exact sequence 
\begin{equation}
    \label{diag:ses-completion}
    \begin{tikzcd}[row sep=0.1em, column sep=2.0em]
        0 \arrow[]{r}{} & D\llbracket{x}\rrbracket(x-\pi) \arrow[hook]{r}{} & 
        D\llbracket{x}\rrbracket \arrow[two heads]{r}{} & \widehat{D} \arrow[]{r}{} & 0, \\ 
        {} & f(x) (x-\pi) \arrow[mapsto]{r}{} & f(x) (x-\pi) & {} & {} \\ 
        {} & {} & \sum_{i \in \mathbb{N}}{d_i x^i} \arrow[mapsto]{r}{} & 
        \left(\sum_{i=0}^{n-1}{d_i \pi^i} + D\pi^n\right)_{n \in \mathbb{N}} & {} 
    \end{tikzcd}
\end{equation}
so in particular $\widehat{D} \cong \coker(D\llbracket{x}\rrbracket(x-\pi) \hookrightarrow 
D\llbracket{x}\rrbracket) \cong D\llbracket{x}\rrbracket/D\llbracket{x}\rrbracket(x-\pi)$, 
the formal power series modulo those that are divisible by $(x - \pi)$. 
As we will justify below, $D[\pi^{\infty}]$ is the injective hull of $D/D\pi$ and 
$\widehat{D}$ is the pure-injective hull of $D$. 

We encourage the reader to check the correctness of the above statements, 
as well as to consult~\cite{matsumura}*{p.~146 Example 2, Theorem 8.12, and Appendix A}. 
To build some familiarity with these objects, we showcase the following. 

\begin{exam}
    \label{exam:dvr-localization-series}
    The following are prototypical discrete valuation rings. 
    \begin{enumerate}
        \item $D = \mathbb{Z}_{(p)}$ the localization of $\mathbb{Z}$ at a prime 
            $p \in \mathbb{Z}$, it has maximal ideal $p\mathbb{Z}_{(p)}$ with $\pi = p$. 
            Its field of fractions is the rational numbers 
            $Q \cong \mathbb{Q}$. Its quotients are the cyclic groups 
            $D/D\pi^n \cong \mathbb{Z}/p^n \mathbb{Z}$ for $n \in \mathbb{N}$. 
            Its Pr{\"u}fer module is the 
            Pr{\"u}fer $p$-group $D[\pi^{\infty}] \cong \mathbb{Z}(p^{\infty})$. 
            Its $\pi$-adic completion is the $p$-adic integers 
            $\widehat{D} \cong \mathbb{Z}_{p}$. 
        \item $D = K\llbracket{t}\rrbracket$ 
            the ring of power series with coefficients in a field $K$, 
            it has maximal ideal $t K\llbracket{t}\rrbracket$ with $\pi = t$. 
            Its field of fractions is the Laurent series 
            $Q \cong K(\!({t})\!)$. Its quotients are the truncated polynomials 
            $D/D\pi^n \cong K[t]/(t^n)$ for $n \in \mathbb{N}$. 
            Its Pr{\"u}fer module is the principal parts of the Laurent series 
            $D[\pi^{\infty}] \cong \frac{1}{t} K\left[\frac{1}{t}\right]$, 
            with $K\llbracket{t}\rrbracket$ acting by multiplication and then 
            removing the terms of non-negative degree. 
            Its $\pi$-adic completion is itself 
            $\widehat{D} \cong K\llbracket{t}\rrbracket$. 
    \end{enumerate}
\end{exam}

\begin{exam}
    \label{exam:endo-fractions-completion}
    The following are isomorphisms of rings. 
    \begin{enumerate}
        \item $\mathrm{End}_{D}(Q) \cong Q$. 
            To see this, let $f \in \mathrm{End}_{D}(Q)$. 
            Then $f(d/c)c = f(d) = f(1)d$ for all $d/c \in Q$, 
            so $f(d/c) = f(1) d/c$ in $Q$, implying that $f$ is 
            fully determined by $f(1) \in Q$. 
        \item $\mathrm{End}_{D}(\widehat{D}) \cong \widehat{D}$. 
            To see this, let $f \in \mathrm{End}_{D}(\widehat{D})$. Note that 
            $p_n : \widehat{D} \to D/D\pi^n$ given by 
            $p_n((\sum_{i=0}^{m-1}d_{i}\pi^i + D\pi^m)_{m \in \mathbb{N}}) = 
            \sum_{i=0}^{n-1}d_{i}\pi^i + D\pi^n$, 
            where $d_m \in D$ for all $m \in \mathbb{N}$, 
            is surjective and has $\ker(p_n) = \widehat{D}\pi^n$. 
            Thus for each $n \in \mathbb{N}$ we can write any given 
            $\widehat{d} \in \widehat{D}$ as $\widehat{d} = b_n + \widehat{c_n}\pi^n$ 
            for some $b_n \in D$ and $\widehat{c_n} \in \widehat{D}$, 
            and moreover 
            $\bigcap_{n \in \mathbb{N}}{\widehat{D}\pi^n} = 
            \bigcap_{n \in \mathbb{N}}{\ker(p_n)} = 0$. 
            In particular $f(\widehat{d}) = f(b_n + \widehat{c_n}\pi^n) = 
            f(1) b_n + f(\widehat{c_n})\pi^n$ so $f(\widehat{d}) - f(1)\widehat{d} 
            = (f(\widehat{c_n}) - f(1)\widehat{c_n})\pi^n \in \widehat{D}\pi^n$ 
            for each $n \in \mathbb{N}$. Then $f(\widehat{d}) - f(1)\widehat{d} \in 
            \bigcap_{n \in \mathbb{N}}{\widehat{D}\pi^n} = 0$, so 
            $f(\widehat{d}) = f(1)\widehat{d}$, implying that $f$ is fully determined 
            by $f(1) \in \widehat{D}$. 
    \end{enumerate}
\end{exam}

\section{The points of \texorpdfstring{$\mathrm{Zg}(D)$}{the Ziegler spectrum}}
\label{sec:zg-points}

In this section we define the Ziegler spectrum as a set of points, following~\cite{ziegler} 
and~\cite{prest}. 

\begin{defi}[\cite{ziegler}*{p.~166} and~\cite{prest}*{\S 5.1.1}]
    \label{defi:zg-points}
    The set of points of the \emph{Ziegler spectrum} of $D$, denoted $\mathrm{Zg}(D)$, 
    is the set of isomorphism classes of indecomposable pure-injective modules over $D$. 
\end{defi}

To determine the Ziegler spectrum of $D$, we recall some definitions and results 
concerning purity of modules and their maps. 

\begin{defi}[\cite{ziegler}*{p.~155} and~\cite{prest}*{Remark~2.1.1}]
    \label{defi:pure-embedding}
    Let $f : M \to N$ be an injective map of modules. 
    We say that $f$ is \emph{pure} when for every finite system of equations with 
    coefficients in $D$ and constant terms from $M$, if there is a solution in $N$ 
    then there is a solution in $M$. 
\end{defi}

Denote a system of equations with coefficients in $D$, variables 
$\vec{x} = [x_1, \dots, x_{r}]$, and constant term $\vec{m} \in M^{s}$ by 
$\theta(\vec{x},\vec{m})$. Denote the set of solutions 
$\{ \vec{\ell} \in M^{r} \mid \theta(\vec{\ell},\vec{m}) \}$ by $\theta(M,\vec{m})$. 
An injective map $f : M \to N$ is pure when given $\theta(\vec{x},\vec{m})$ 
such that $\theta(N,f(\vec{m})) \neq \emptyset$ then 
$\theta(M,\vec{m}) \neq \emptyset$, where $f(\vec{m})$ is understood to be the 
application of $f$ to each entry of $\vec{m}$. 

\begin{prop}[\cite{warfield}*{Proposition 3}, \cite{matsumura}*{Appendix to \S 7}, 
    and~\cite{prest}*{Proposition 2.1.28}]
    \label{prop:pure-tensor}
    Let $f : M \to N$ be an injective map of modules. The following are equivalent. 
    \begin{enumerate}
        \item $f : M \to N$ is pure.
        \item $f \otimes_{D} \id_{L} : M \otimes_{D} L \to N \otimes_{D} L$ 
            is an injective map of Abelian groups for every 
            $L$ finitely presented module.
    \end{enumerate}
\end{prop}

\begin{exam}[compare with~\cite{warfield}*{Theorem 3}]
    \label{exam:pure-embedding}
    There is a natural pure embedding $D \to \widehat{D}$. To see this, note first that 
    taking the inverse limit of the inverse system of short exact sequences 
    \begin{equation}
        \label{diag:ses-ideals}
        \{
        \begin{tikzcd}
            0 \arrow[]{r}{} & 
            D\pi^n \arrow[hook]{r}{} & 
            D \arrow[two heads]{r}{} & 
            D/D\pi^n \arrow[]{r}{} & 0 
        \end{tikzcd}
        \}_{n \in \mathbb{N}}
    \end{equation}
    gives the exact sequence 
    \begin{equation}
        \label{diag:ses-ideals-limit}
        \begin{tikzcd}
            0 \arrow[]{r}{} 
            & \varprojlim_{n \in \mathbb{N}} {D\pi^n} 
            \arrow[hook]{r}{} \arrow[]{d}{\cong} & 
            \varprojlim_{n \in \mathbb{N}} {D} 
            \arrow[]{r}{} \arrow[]{d}{\cong} & 
            \varprojlim_{n \in \mathbb{N}} {D/D\pi^n} \arrow[]{d}{=} \\ 
            {} & 0 \arrow[]{r}{} & D \arrow[]{r}{} & \widehat{D} 
        \end{tikzcd}
    \end{equation}
    because the inverse limit is a left exact functor and 
    \begin{equation}
        \label{eq:Dpin-limit-zero}
        \varprojlim_{n \in \mathbb{N}} {D\pi^n} \cong 
        \bigcap_{n \in \mathbb{N}} {D\pi^n} = 0 
    \end{equation}
    because $D$ is a Noetherian domain, 
    see~\cite{am}*{Proposition 10.2 and Corollary 10.18}. 
    This natural map $D \to \widehat{D}$ is thus injective, and 
    it coincides with the natural map $D \to \widehat{D} \otimes_{D} D$. 
    In fact, the natural map $L \to \widehat{D} \otimes_{D} L$ 
    is injective for any finitely presented module $L$, because its kernel is 
    \begin{equation}
        \label{eq:DhatL-kernel}
        \ker\left(
        \begin{tikzcd}
            L \arrow[]{r}{} & 
            {\displaystyle  \varprojlim_{n \in \mathbb{N}} {\frac{L}{L\pi^n}}}
            \cong \widehat{D} \otimes_{D} L 
        \end{tikzcd}
        \right) \cong \bigcap_{n \in \mathbb{N}} {L\pi^n} \cong 0, 
    \end{equation}
    see~\cite{am}*{Proposition 10.13, Theorem 10.17, and Corollary 10.19}. 
    Since $D \otimes_{D} L$ 
    is a finitely presented module when $L$ is a finitely presented module, 
    \begin{equation}
        \label{diag:completion-pure-inj}
        \begin{tikzcd}
            D \otimes_{D} L \arrow[]{r}{} 
            & \widehat{D} \otimes_{D} D \otimes_{D} L 
            \cong \widehat{D} \otimes_{D} L 
        \end{tikzcd}
    \end{equation}
    is injective. Thus $D \to \widehat{D}$ is a pure embedding by 
    Proposition~\ref{prop:pure-tensor}. We encourage the reader to 
    check that this map sends an element $d \in D$ to the 
    constant sequence $(d + D\pi^n)_{n \in \mathbb{N}} \in \widehat{D}$. 
\end{exam}

\begin{defi}[\cite{warfield}*{p.~700 and p.~703}, 
    \cite{ziegler}*{p.~158 and p.~159}, 
    and~\cite{prest}*{\S 4.3.1}]
    \label{defi:pure-injective}
    We say that a module $P$ is \emph{pure-injective} when 
    for all $f : M \to N$ pure embedding of modules and 
    for all $g : M \to P$ map of modules 
    there exists a map $h : N \to P$ such that $h f = g$. 
    \begin{equation}
        \label{diag:pure-injective}
        \begin{tikzcd}
            0 \arrow[]{r}{} & M \arrow[hook]{r}{f} \arrow[swap]{d}{g} 
            & N \arrow[dotted]{dl}{h} \\ 
            {} & P & {} 
        \end{tikzcd}
    \end{equation}
\end{defi}

\begin{exam}
    \label{exam:pure-inj}
    An injective hull of a module $M$ is an injective module $E$ containing $M$ 
    such that $Dx \cap M \neq 0$ for all $0 \neq x \in E$, and any two injective 
    hulls of a module $M$ are isomorphic over $M$, see \cite{lam}*{\S 3D}. We 
    use them below. 
    \begin{enumerate}
        \item The field of fractions $Q$ is an injective module because 
            of Baer's criterion. In fact, since $D \subseteq Q$ 
            and every $0 \neq q \in Q$ can be written 
            as $q = a/b$ for some $a,b\in D$ with $b \neq 0$, 
            we have $Dq \cap D \ni bq = a \neq 0$, 
            so $Q \cong \mathrm{InjHull}(D)$. 
        \item The module $D[\pi^{\infty}] \cong Q/D$ is injective because $Q$ is 
            divisible, making $Q/D$ divisible, allowing us to apply Baer's 
            criterion. In fact, $Q/D$ is the injective hull of $D/D\pi$ because 
            \begin{equation}
                \label{diag:inj-hull-local}
                \begin{tikzcd}[row sep=0.1em]
                    D / D\pi \arrow[]{r}{} & Q / D \\ 
                    d + D\pi \arrow[mapsto]{r}{} & \frac{d}{\pi} + D 
                \end{tikzcd}
            \end{equation}
            is an embedding with image $\frac{1}{\pi}D/D$, and every $0 \neq q + D \in Q/D$ 
            can be written as $u/\pi^n + D \in \frac{1}{\pi^n}D/D$ 
            where $u \in D$ is a unit and $n \in \mathbb{N}_{>0}$, 
            whence $D (q + D) \ni \pi^{n-1} (q + D) = u/\pi + D \in \frac{1}{\pi}D/D$ 
            and $D (q + D) \cap (\frac{1}{\pi}D/D) \neq 0$ with $\frac{1}{\pi}D/D\cong D/D\pi$. 
            We then have the isomorphisms 
            \begin{equation}
                \label{eq:prufer-inj-hull}
                D[\pi^{\infty}] \cong \varinjlim_{n \in \mathbb{N}} {\frac{D}{D\pi^n}} 
                \cong \frac{Q}{D} \cong \frac{D\left[\frac{1}{\pi}\right]}{D} 
                \cong \mathrm{InjHull}\left( \frac{D}{D\pi} \right). 
            \end{equation}
            We encourage the reader to compare this 
            with~\cite{lam}*{(3.36) Example}. 
        \item The module $\widehat{D}$ is pure-injective~\cite{warfield}*{Theorem 3}. 
            We will use the following facts. First, Artinian modules are linearly 
            compact~\cite{zelinsky}*{Proposition 5}. 
            Second, the inverse limit of linearly compact modules is linearly 
            compact~\cite{zelinsky}*{Proposition 4}. 
            Third, over a commutative ring being linearly compact implies 
            being algebraically compact~\cite{warfield}*{Proposition 9}. 
            Fourth, being algebraically 
            compact is equivalent to being pure-injective \cite{warfield}*{Theorem 2}. 
            Now, $\widehat{D}$ is linearly compact with the inverse limit topology 
            because it is the inverse limit of the Artinian modules 
            $D/D\pi^n$ for $n \in \mathbb{N}_{>0}$ with the discrete topology. 
            Thus $\widehat{D}$ is algebraically compact, so it is pure-injective. 
            In fact, it is the pure-injective hull of $D$, 
            see again~\cite{warfield}*{Theorem 3}, as well 
            as~\cite{prest}*{\S 4.3.3}. 
        \item Any module of finite endolength (that is, of finite length over its 
            endomorphism ring) is pure-injective, 
            see~\cite{crawley-boevey}*{4.1 Proposition and 3.1 Theorem} 
            and~\cite{prest}*{Corollary 4.4.24}. 
            This can be proven by a detour through algebraic compactness, the curious 
            reader could first consult~\cite{am}*{p.~64} and~\cite{prest}*{\S 1.1.1}, 
            after which we direct them to~\cite{ziegler}*{\S 2}, 
            \cite{prest}*{Theorem 4.4.5}, and~\cite{ziegler}*{Lemma 3.5}. 
    \end{enumerate}
\end{exam}

\begin{theo}[\cite{ziegler}*{Lemma 5.1}, \cite{marubayashi}*{\S 4 and \S 5}, 
    and~\cite{prest}*{Theorem 5.2.2}]
    \label{theo:ziegler-points}
    The following are all the indecomposable pure-injective modules of $D$. 
    \begin{enumerate}
        \item $D/D\pi^n$, for $n \in \mathbb{N}_{>0}$. 
        \item $D[\pi^{\infty}]$, the Pr{\"u}fer module of $D$. 
        \item $\widehat{D}$, the $\pi$-adic completion of $D$. 
        \item $Q$, the field of fractions of $D$. 
    \end{enumerate}
\end{theo}

\begin{proof}[Proof sketch]
    We have the necessary tools to show that the modules of the list 
    above are indecomposable pure-injective. 

    The quotients $D/D\pi^n$ for $n \in \mathbb{N}_{>0}$ are 
    Artinian rings and $\mathrm{End}_{D}(D/D\pi^n) \cong D/D\pi^n$, 
    so $D/D\pi^n$ is of finite endolength, which by Example~\ref{exam:pure-inj} 
    implies that $D/D\pi^n$ are pure-injective. 
    Example~\ref{exam:pure-inj} 
    justifies that $\widehat{D}$ is pure-injective, 
    and that $D[\pi^{\infty}]$ and $Q$ are injective. 
    Inspecting Definition~\ref{defi:pure-injective} shows that all injective modules 
    are pure-injective modules, so $D[\pi^{\infty}]$ and $Q$ are pure-injective. 

    The proper submodules of the quotients $D/D\pi^n$ for $n \in \mathbb{N}_{>0}$ 
    are $D\pi^m/D\pi^n$ for $0 < m \leq n$, 
    these submodules of $D/D\pi^n$ form a chain, so $D/D\pi^n$ is indecomposable. 
    The proper submodules of $D[\pi^{\infty}] \cong Q/D$ are 
    \begin{equation}
        \label{eq:prufer-submodules}
        \frac{\frac{1}{\pi^n}D}{D} = 
        \{0\} \cup \left\{ \frac{u}{\pi^m} + D \mathrel{}\middle|\mathrel{} 
        u \notin D\pi \text{ and } 1 \leq m \leq n \right\} 
    \end{equation}
    for $n \in \mathbb{N}$, these submodules of $D[\pi^{\infty}]$ form 
    a chain, so $D[\pi^{\infty}]$ is indecomposable. 
    We have $\mathrm{End}_{D}(\widehat{D}) \cong \widehat{D}$ by 
    Example~\ref{exam:endo-fractions-completion}, so a decomposition of $\widehat{D}$ 
    into two direct summands gives two idempotents. Since the ideal 
    $D\llbracket{x}\rrbracket(x-\pi) \subsetneq D\llbracket{x}\rrbracket$ 
    is prime, the quotient 
    $\widehat{D} \cong D\llbracket{x}\rrbracket/D\llbracket{x}\rrbracket(x-\pi)$ 
    is a domain, so it only has $0$ and $1$ as idempotents. Thus $\widehat{D}$ is 
    indecomposable. 
    We have $\mathrm{End}_{D}(Q) \cong Q$ by Example~\ref{exam:endo-fractions-completion}, 
    so the above reasoning justifies that the field $Q$ is indecomposable. 

    We do not have the necessary tools to show that the list above is, up to isomorphism, 
    complete. To the best of the author's knowledge, every known justification of this 
    involves a case-by-case analysis. For the curious reader interested in algebraic 
    compactness, we provide the following outline. First, every indecomposable 
    pure-injective module is either injective or contains no non-zero elements of 
    infinite height~\cite{warfield}*{Proposition 11}. Second, the indecomposable 
    injective modules 
    are $D[\pi^{\infty}]$ and $Q$ by~\cite{matlis}*{Proposition 3.1} and 
    Example~\ref{exam:pure-inj}. Third, a non-torsion-free indecomposable pure-injective 
    module with no non-zero elements of infinite height is isomorphic to 
    $D/D\pi^{n}$ for some $n \in \mathbb{N}_{>0}$, which can be proven 
    using~\cite{warfield}*{Proposition 2 and Corollary 5}. 
    Fourth, a torsion-free indecomposable 
    pure-injective module with no non-zero elements of infinite height is 
    isomorphic to $\widehat{D}$, which can be proven 
    using~\cite{warfield}*{Theorem 5}. 
    Finally, the modules in the list above are pairwise non-isomorphic, because 
    the torsion-free modules are exactly $Q$ and $\widehat{D}$, the divisible 
    modules are exactly $Q$ and $D[\pi^{\infty}]$, and for each $n \in \mathbb{N}_{>0}$ 
    the only module of length $n$ is exactly $D/D\pi^n$. 
\end{proof}

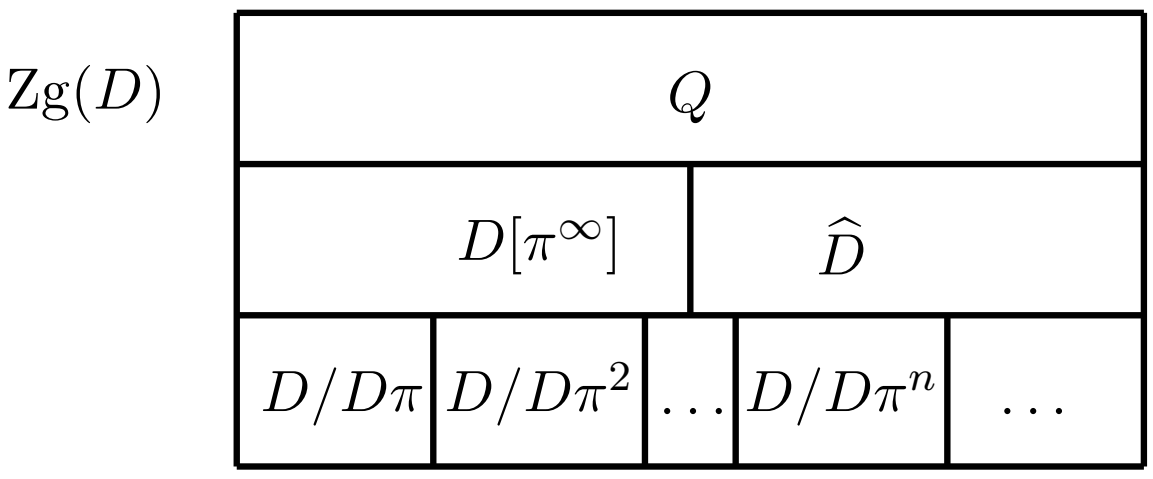
\begin{figure}[h]
    \begin{center}
        \begin{tikzpicture}
            \draw[-][very thick] (-3,0) -- (3,0); 
            \draw[-][very thick] (3,0) -- (3,3); 
            \draw[-][very thick] (3,3) -- (-3,3); 
            \draw[-][very thick] (-3,3) -- (-3,0); 
            \node [label={$\mathrm{Zg}(D)$}] at (-4,2){}; 

            \draw[-][very thick] (-3,2) -- (3,2); 
            \node [label={$Q$}] at (0,2){}; 

            \draw[-][very thick] (-3,1) -- (3,1); 
            \draw[-][very thick] (0,2) -- (0,1); 
            \node [label={$D[\pi^{\infty}]$}] at (-1,1){}; 
            \node [label={$\widehat{D}$}] at (1,1){}; 

            \draw[-][very thick] (-1.7,1) -- (-1.7,0); 
            \draw[-][very thick] (-0.3,1) -- (-0.3,0); 
            \draw[-][very thick] (0.3,1) -- (0.3,0); 
            \draw[-][very thick] (1.7,1) -- (1.7,0); 
            \node [label={$D/D\pi$}] at (-2.3,0){}; 
            \node [label={$D/D\pi^2$}] at (-1.0,0){}; 
            \node [label={$\cdots$}] at (0.05,0){}; 
            \node [label={$D/D\pi^n$}] at (1.0,0){}; 
            \node [label={$\cdots$}] at (2.3,0){}; 
        \end{tikzpicture}
    \end{center}
    \caption{The points of the space $\mathrm{Zg}(D)$.}
    \label{fig:points-zg}
\end{figure}

Following~\cite{prest0}*{Theorem 3.3} and~\cite{ringel}*{p.~106}, 
we call the modules $D/D\pi^n$ for 
$n \in \mathbb{N}_{>0}$ points of \emph{finite length}, 
we call the module $D[\pi^{\infty}]$ a \emph{Pr{\"u}fer} point, 
we call the module $\widehat{D}$ an \emph{adic} point, 
and we call the module $Q$ a \emph{generic} point. 
We can now draw the points of the Ziegler spectrum of $D$ as 
in Figure~\ref{fig:points-zg}. 

The reason for this arrangement is that it captures the 
Cantor--Bendixson rank of the points, which measures how far points are from 
being isolated (see~\cite{ziegler}*{p.~190} and~\cite{prest}*{p.~260} for 
our specific context, see~\cite{kechris}*{\S 6.C} for the general notion). 
Namely, $Q$ has Cantor--Bendixson rank $2$, 
$D[\pi^{\infty}]$ and $\widehat{D}$ both have Cantor--Bendixson rank $1$, 
and each of the $D/D\pi^n$ for $n \in \mathbb{N}_{>0}$ has Cantor--Bendixson rank $0$. 
This means that the isolated points of $\mathrm{Zg}(D)$ are exactly 
$D/D\pi^n$ for $n \in \mathbb{N}_{>0}$, the isolated points of 
$\mathrm{Zg}(D) \setminus \{ D/D\pi^n \mid n \in \mathbb{N}_{>0}\}$ are 
exactly $D[\pi^{\infty}]$ and $\widehat{D}$, and the isolated point of $\mathrm{Zg}(D) 
\setminus \{ D[\pi^{\infty}], \widehat{D}, D/D\pi^n \mid n \in \mathbb{N}_{>0} \}$ is $Q$. 

Similarly, the length and endolength of these modules will also give topological 
information about the picture, see Example~\ref{exam:zg-closed-points}. 
The points $Q$, 
$D[\pi^{\infty}]$, and $\widehat{D}$ do not have finite length, 
and for $n \in \mathbb{N}_{>0}$ the length of $D/D\pi^n$ is $n$. 
The endolength of $Q$ is $1$, 
$D[\pi^{\infty}]$ and $\widehat{D}$ do not have finite endolength, 
and for $n \in \mathbb{N}_{>0}$ the endolength of $D/D\pi^n$ is $n$. 

We encourage the reader to compare 
Example~\ref{exam:dvr-localization-series} 
with the above discussion. 

\section{The topology of \texorpdfstring{$\mathrm{Zg}(D)$}{the Ziegler spectrum}}
\label{sec:zg-topology}

In this section we give the Ziegler spectrum a topology, following~\cite{ziegler} 
and~\cite{prest}. 
A basis of opens for this topology will be defined 
in terms of positive primitive conditions, 
which describe solutions of linear equations in terms of logical operators. 
These conditions provide the aforementioned connection between model theory 
and representation theory. 

\begin{defi}[\cite{ziegler}*{p.~153} and~\cite{prest}*{\S 1.1.1}]
    \label{def:pp-condition}
    A \emph{positive primitive condition}, denoted $\phi$, 
    is a logical condition having the form 
    \begin{equation}
        \label{eq:pp-condition}
        \exists x_{k+1},\dots,x_{n} \bigwedge_{j = 1}^{m} 
        {\sum_{i = 1}^{n} {x_{i} d_{ij}} = 0}
    \end{equation}
    where $k, m, n \in \mathbb{N}$ are fixed, 
    $x_1, \dots, x_k$ are \emph{free} variables, 
    $x_{k+1}, \dots, x_n$ are \emph{bound} variables, 
    and $\{ d_{ij} \}_{i = 1,\dots,n}^{j = 1,\dots,m} \subseteq D$. 
    Given a module $M$, 
    we denote by $\phi(M)$ the set of solutions to the above system of equations. 
    Namely
    \begin{equation}
        \label{eq:solution-pp-condition}
        \phi(M) = \left\{ [x_{1},\dots,x_{k}] \in M^{k} \mathrel{}\middle|\mathrel{} 
        \exists x_{k+1},\dots,x_{n} \in M \text{ with } 
        \bigwedge_{j = 1}^{m} {\sum_{i = 1}^{n} {x_{i} d_{ij}} = 0} \right\}. 
    \end{equation}
\end{defi}

Observe that the set of solutions $\phi(M)$ is an Abelian group 
and that the set of solutions of $\phi + \psi$ is 
$(\phi + \psi)(M) = \phi(M) + \psi(M)$. 

\begin{exam}
    \label{exam:pp-condition}
    The following are positive primitive conditions.
    \begin{enumerate}
        \item The system of equations $\theta(\vec{x},\vec{0})$ 
            after Definition~\ref{defi:pure-embedding}. 
        \item The condition $I x = 0$ for $I$ an ideal of $D$, meaning 
            $I$ annihilates $x$. 
            Writing $I = (g_{1},\dots,g_{n})$ for some generators $g_{1}, \dots, g_{n}$, 
            this condition is $\wedge_{i = 1}^{n} x g_{i} = 0$. 
        \item The condition $I \mid x$ for $I$ an ideal of $D$, meaning 
            $I$ divides $x$. 
            Writing $I = (g_{1},\dots,g_{n})$ as before, this condition is 
            $\exists x_{1},\dots,x_{n} \left( x = \sum_{i = 1}^{n} {x_{i} g_{i}} \right)$. 
    \end{enumerate}
\end{exam}

\begin{defi}[\cite{ziegler}*{Theorem 4.9} and~\cite{prest}*{\S 5.1.1 and \S 5.1.2}]
    \label{defi:zg-topology}
    The sets 
    \begin{equation}
        \left(\frac{\phi}{\psi}\right) 
        = \{ N \in \mathrm{Zg}(D) \mid \phi(N) \geq \psi(N) \text{ and } \phi(N) \neq \psi(N)\}, 
    \end{equation}
    where $\phi$ and $\psi$ are positive primitive conditions with the same free variables 
    satisfying $\phi(M) \geq \psi(M)$ for all modules $M$, 
    form a basis of opens of $\mathrm{Zg}(D)$. 
\end{defi}

This is equivalent to the usual definition giving the closed sets of 
$\mathrm{Zg}(D)$ in terms of definable subcategories, 
whose objects are the modules 
$M$ satisfying $\phi(M) = \psi(M)$ for all $\phi / \psi \in P$ where $P$ 
is a fixed set of pairs of positive primitive conditions. 
Namely, letting $\mathcal{X}$ be a definable subcategory of modules, 
the closed sets of $\mathrm{Zg}(D)$ are the set of isomorphism classes of 
indecomposable pure-injective modules in $\mathcal{X}$. 
We refer the reader to~\cite{ziegler}*{Corollary 4.10} 
and~\cite{prest}*{\S 3.4.1 and Corollary 5.1.6} 
for more details. 

To illustrate how to work with the basic opens of $\mathrm{Zg}(D)$, 
and because it is key for Corollary~\ref{coro:zg-compact}, 
we prove the following. 

\begin{lemm}[compare with~\cite{ziegler}*{Example 9.5} 
    and~\cite{prest}*{Theorem 5.2.3}]
    \label{lemm:field-fractions-neighborhood-basis}
    Let $(\phi/\psi)$ be a basic open of $\mathrm{Zg}(D)$ containing $Q$. 
    Then there exists an $r \in \mathbb{N}$ such that $(\phi/\psi)$ contains 
    $\mathrm{Zg}(D) \setminus \left\{ D/D\pi^s \mathrel{}\middle|\mathrel{} 
    1 \leq s \leq r \right\}$. 
\end{lemm}

\begin{proof}
    The positive primitive conditions $\phi$ and $\psi$ have the same free variables, 
    say $x_1, \dots, x_k$. Adding bound variables with zero coefficients we may 
    assume that these are $x_{k+1}, \dots, x_{n}$, so 
    let $\sum_{i=1}^{n}x_i d_{ij} = 0$ for 
    $1 \leq j \leq m$ be the equations determining $\psi$. 

    Let $Q \in (\phi/\psi)$, then there exists 
    $\vec{q} \in \phi(Q)$ with $\vec{q} \notin \psi(Q)$, say 
    $\vec{q} = [q_1, \dots, q_k] \in Q^k$. 
    Let $q_{k+1}, \dots, q_{n} \in Q$ be values of the bound variables such that 
    $q_1, \dots, q_n$ are a solution to the system of linear equations with 
    coefficients in $D$ determining $\phi$. Since multiplying a solution by 
    $\pi \in D$ also gives a solution, we may remove the denominators and assume 
    $q_1, \dots, q_n \in D$, where after scaling we still have $\vec{q} \notin \psi(Q)$ 
    because $\pi$ is a unit in $Q$. 
    The system of equations $\sum_{i=k+1}^{n}x_i d_{ij} = - \sum_{i=1}^{k}q_i d_{ij}$ 
    for $1 \leq j \leq m$ has no solution in $Q$ because $\vec{q} \notin \psi(Q)$. 
    Thus we can find a linear combination of these equations 
    where the left side of the equality 
    vanishes but the right side of the equality does not, 
    so there exist $a_1, \dots, a_m \in Q$ 
    such that $\sum_{j=1}^{m}d_{ij} a_j = 0$ for all $k+1 \leq i \leq n$ and 
    $\sum_{j=1}^{m}\sum_{i=1}^{k}q_i d_{ij} a_j \neq 0$. 
    Multiplying again by a power of $\pi$, we may assume $a_1, \dots, a_m \in D$, 
    and set $b_i = \sum_{j=1}^{m} d_{ij} a_j$ for $1 \leq i \leq k$. 
    Then $\sum_{i=1}^{k} x_i b_i = 0$ for all $N \in \mathrm{Zg}(D)$ and all 
    $[x_1, \dots, x_k] \in \psi(N)$. Also $D \ni \sum_{i=1}^{k} q_i b_i \neq 0$ 
    so there exists $u \in D$ a unit and $r \in \mathbb{N}$ such that 
    $\sum_{i=1}^{k} q_i b_i = u \pi^r$. 
    If $N \in \mathrm{Zg}(D)$ with $N\pi^r \neq 0$ 
    then there is $z \in N$ with $z\pi^r \neq 0$, which gives 
    $z\vec{q} \in \phi(N)$ and $z\vec{q} \notin \psi(N)$, 
    thus $\phi(N) \neq \psi(N)$, so $N \in (\phi/\psi)$. 
    The points $D/D\pi^s \in \mathrm{Zg}(D)$ for $1 \leq s \leq r$ are 
    exactly the $N \in \mathrm{Zg}(D)$ satisfying $N\pi^r = 0$, so 
    $(\phi/\psi)$ contains 
    $\mathrm{Zg}(D) \setminus \left\{ D/D\pi^s \mathrel{}\middle|\mathrel{} 
    1 \leq s \leq r \right\}$. 
\end{proof}

\begin{exam}[\cite{ziegler}*{Example 9.5} and~\cite{prest}*{\S 5.2.1}]
    \label{exam:opens-zg}
    The following open sets contain each of the points of $\mathrm{Zg}(D)$. 
    \begin{enumerate}
        \item $D/D\pi^n$ for $n \in \mathbb{N}_{>0}$ is contained in 
            \begin{equation}
                \label{eq:open-iso}
                \frac{(D\pi^{n-1} \mid x) \wedge (D\pi x = 0)}
                {(D\pi^n \mid x) \wedge (D\pi x = 0)} 
                = \left\{ \frac{D}{D\pi^n} \right\}, 
            \end{equation}
            making it an isolated point. 
        \item $D[\pi^{\infty}]$ is contained in 
            \begin{equation}
                \label{eq:open-prufer}
                \frac{(D\pi x = 0)}{(x = 0)} 
                = \left\{ D[\pi^{\infty}] \right\} \cup 
                \left\{ \frac{D}{D\pi^n} \mathrel{}\middle|\mathrel{} 
                n \in \mathbb{N}_{>0} \right\},
            \end{equation}
            which has a neighborhood basis of opens formed by 
            \begin{equation}
                \label{eq:open-basis-prufer}
                \frac{(D\pi^{n+1} x = 0)}{(D\pi^{n}x = 0)} 
                = \left\{ D[\pi^{\infty}] \right\} \cup 
                \left\{ \frac{D}{D\pi^m} \mathrel{}\middle|\mathrel{} 
                m \in \mathbb{N}_{>n} \right\} 
            \end{equation}
            for all $n \in \mathbb{N}_{>0}$. 
        \item $\widehat{D}$ is contained in 
            \begin{equation}
                \label{eq:open-completion}
                \frac{(x = x)}{(D\pi \mid x)} 
                = \left\{ \widehat{D} \right\} \cup 
                \left\{ \frac{D}{D\pi^n} \mathrel{}\middle|\mathrel{} 
                n \in \mathbb{N}_{>0} \right\},
            \end{equation}
            which has a neighborhood basis of opens formed by 
            \begin{equation}
                \label{eq:open-basis-completion}
                \frac{(D\pi^n \mid x)}{(D\pi^{n+1} \mid x)} 
                = \left\{ \widehat{D} \right\} \cup 
                \left\{ \frac{D}{D\pi^m} \mathrel{}\middle|\mathrel{} 
                m \in \mathbb{N}_{>n} \right\} 
            \end{equation}
            for all $n \in \mathbb{N}_{>0}$. 
        \item $Q$ is contained in the closure of both $D[\pi^{\infty}]$ 
            and $\widehat{D}$, so all open neighborhoods of $Q$ 
            must contain both $D[\pi^{\infty}]$ and $\widehat{D}$, 
            and an open neighborhood of $Q$ can only 
            exclude finitely many of the $D/D\pi^n$ for $n \in \mathbb{N}_{>0}$, 
            see Lemma~\ref{lemm:field-fractions-neighborhood-basis}. 
            A neighborhood basis of opens is formed by 
            \begin{equation}
                \label{eq:open-basis-fractions}
                \frac{(x = x)}{(D\pi^{n}x = 0)} 
                = \mathrm{Zg}(D) \setminus 
                \left\{ \frac{D}{D\pi^m} \mathrel{}\middle|\mathrel{} 
                1 \leq m \leq n \right\} 
                = \frac{(D\pi^{n} \mid x)}{(x = 0)} 
            \end{equation}
            for all $n \in \mathbb{N}_{>0}$. 
    \end{enumerate}
\end{exam}

The open~\eqref{eq:open-basis-fractions} is its own elementary 
dual~\cite{prest}*{\S 1.3.1}, namely 
\begin{equation}
    \label{eq:elementary-dual-Q}
    \mathrm{Dual}\left( \frac{(x = x)}{(D\pi^n x = 0)}\right) = 
    \frac{\mathrm{Dual}(D\pi^n x = 0)}{\mathrm{Dual}(x = x)} = 
    \frac{(D\pi^n \mid x)}{(x = 0)} = 
    \frac{(x = x)}{(D\pi^n x = 0)}, 
\end{equation}
where we used that 
$\mathrm{Dual}(\phi / \psi) = \mathrm{Dual}(\psi) / \mathrm{Dual}(\phi)$ 
for all positive primitive conditions $\phi$ and $\psi$, and that 
$\mathrm{Dual}(I x = 0) = (I \mid x)$ and $\mathrm{Dual}(I \mid x) = (I x = 0)$ 
for all ideals $I$ of $D$. 
Similarly, the opens~\eqref{eq:open-prufer} and~\eqref{eq:open-completion} 
are elementary duals of each other, 
\begin{equation}
    \label{eq:elementary-dual-prufer-completion}
    \mathrm{Dual}\left( \frac{(D\pi x = 0)}{(x = 0)}\right) = 
    \frac{\mathrm{Dual}(x = 0)}{\mathrm{Dual}(D\pi x = 0)} = 
    \frac{(x = x)}{(D\pi \mid x)}, 
\end{equation}
and so are the opens~\eqref{eq:open-basis-prufer} 
and~\eqref{eq:open-basis-completion}, 
\begin{equation}
    \label{eq:elementary-dual-basis-prufer-completion}
    \mathrm{Dual}\left( \frac{(D\pi^{n+1} x = 0)}{(D\pi^n x = 0)}\right) = 
    \frac{\mathrm{Dual}(D\pi^n x = 0)}{\mathrm{Dual}(D\pi^{n+1} x = 0)} = 
    \frac{(D\pi^n \mid x)}{(D\pi^{n+1} \mid x)}. 
\end{equation}
The open~\eqref{eq:open-iso} is also its own elementary dual, 
\begin{equation}
    \label{eq:elementary-dual-iso}
    \begin{aligned}
        \mathrm{Dual} 
        & \left( \frac{(D\pi^{n-1} \mid x) \wedge (D\pi x = 0)}
        {(D\pi^n \mid x) \wedge (D\pi x = 0)} \right) = 
        \frac{\mathrm{Dual}((D\pi^n \mid x) \wedge 
        (D\pi x = 0))}{\mathrm{Dual}((D\pi^{n-1} \mid x) \wedge 
        (D\pi x = 0))} \\ 
        & = \frac{(D\pi^n x = 0) + (D\pi \mid x)}{(D\pi^{n-1} x = 0) 
        + (D\pi \mid x)} = \frac{(D\pi^{n-1} \mid x) \wedge 
        (D\pi x = 0)}{(D\pi^n \mid x) \wedge (D\pi x = 0)} 
        = \left\{ \frac{D}{D\pi^n} \right\}, 
    \end{aligned}
\end{equation}
where in the second equality we used that 
$\mathrm{Dual}(\phi \wedge \psi) = \mathrm{Dual}(\phi) + \mathrm{Dual}(\psi)$ 
for all positive primitive conditions $\phi$ and $\psi$, 
and in the third equality we used that multiplication by $\pi^{n-1}$ induces 
an isomorphism of groups (implying the claimed equality of sets). 

This duality explains the symmetry of Figure~\ref{fig:points-zg} and 
the following pictures, 
as it fixes $Q$ and $D/D\pi^n$ for all $n \in \mathbb{N}_{>0}$, 
while exchanging $D[\pi^{\infty}]$ and $\widehat{D}$. 
We refer the reader to~\cite{herzog}*{\S 2 and Proposition 4.4} 
and~\cite{prest}*{\S 5.4} for more details. 

\begin{exam}[\cite{ziegler}*{Theorem 5.2} and~\cite{prest}*{Theorem 5.2.3}]
    \label{exam:zg-closed-points}
    A direct inspection determines that 
    the closed points of $\mathrm{Zg}(D)$ are 
    exactly $Q$ and $D/D\pi^n$ for $n \in \mathbb{N}_{>0}$. 
    The conceptual reason is that points of finite endolength are 
    closed~\cite{prest}*{Theorem 5.1.12}. 
    Explicitly, the complement of $Q$ is 
    $\mathrm{Zg}(D) \setminus \{Q\} = \{D[\pi^{\infty}], \widehat{D}\} \cup 
    \{D/D\pi^n \mid n \in \mathbb{N}_{>0}\}$, which is a union of sets of the 
    form~\eqref{eq:open-prufer} and~\eqref{eq:open-completion}, 
    the complement of $D/D\pi^n$ for $n \in \mathbb{N}_{>0}$ is 
    $\mathrm{Zg}(D) \setminus \{D/D\pi^n\} = 
    \bigcup_{m=1}^{n-1} \{ D/D\pi^m \} \cup (\mathrm{Zg}(D) \setminus 
    \{ D/D\pi^m \mid 1 \leq m \leq n \})$, which is a union of sets of the 
    form~\eqref{eq:open-iso} and~\eqref{eq:open-basis-fractions}, 
    and $Q$ is contained in the closure of both $D[\pi^{\infty}]$ 
    and $\widehat{D}$. In particular, 
    \begin{equation}
        \label{eq:points-closure}
        \overline{\{ Q \}} = \{ Q \}, 
        \enspace 
        \overline{\left\{ D[\pi^{\infty}] \right\}} = 
        \left\{ Q, D[\pi^{\infty}] \right\}, 
        \enspace 
        \overline{\left\{ \widehat{D} \right\}} = 
        \left\{ Q, \widehat{D} \right\}, 
        \enspace 
        \overline{\left\{ \frac{D}{D\pi^n} \right\}} = 
        \left\{ \frac{D}{D\pi^n} \right\}. 
    \end{equation}
\end{exam}

We now draw a typical open set containing each of the points of $\mathrm{Zg}(D)$. 
The opens~\eqref{eq:open-iso} look like 
\vspace{\intextsep}
\begin{center}
    \begin{tikzpicture}
        \draw[-][very thick] (-3,0) -- (3,0); 
        \draw[-][very thick] (3,0) -- (3,3); 
        \draw[-][very thick] (3,3) -- (-3,3); 
        \draw[-][very thick] (-3,3) -- (-3,0); 
        \node [label={$\mathrm{Zg}(D)$}] at (-4,2){}; 
        \node [label={$\left\{ \frac{D}{D\pi^n} \right\}$}] at (4,0){}; 

        \fill[magenta!30] (0.3,1) -- (0.3,0.02) -- (1.7,0.02) -- (1.7,1);

        \draw[-][very thick] (-3,2) -- (3,2); 
        \node [label={$Q$}] at (0,2){}; 

        \draw[-][very thick] (-3,1) -- (3,1); 
        \draw[-][very thick] (0,2) -- (0,1); 
        \node [label={$D[\pi^{\infty}]$}] at (-1,1){}; 
        \node [label={$\widehat{D}$}] at (1,1){}; 

        \draw[-][very thick] (-1.7,1) -- (-1.7,0); 
        \draw[-][very thick] (-0.3,1) -- (-0.3,0); 
        \draw[-][very thick] (0.3,1) -- (0.3,0); 
        \draw[-][very thick] (1.7,1) -- (1.7,0); 
        \node [label={$D/D\pi$}] at (-2.3,0){}; 
        \node [label={$D/D\pi^2$}] at (-1.0,0){}; 
        \node [label={$\cdots$}] at (0.05,0){}; 
        \node [label={$D/D\pi^n$}] at (1.0,0){}; 
        \node [label={$\cdots$}] at (2.3,0){}; 
    \end{tikzpicture}
\end{center}
\vspace{\intextsep}
the opens~\eqref{eq:open-basis-prufer} look like 
\vspace{\intextsep}
\begin{center}
    \begin{tikzpicture}
        \draw[-][very thick] (-3,0) -- (3,0); 
        \draw[-][very thick] (3,0) -- (3,3); 
        \draw[-][very thick] (3,3) -- (-3,3); 
        \draw[-][very thick] (-3,3) -- (-3,0); 
        \node [label={$\mathrm{Zg}(D)$}] at (-4,2){}; 
        \node [label={$\left\{ D[\pi^{\infty}] \right\} \cup 
            \left\{ \frac{D}{D\pi^m} \mathrel{}\middle|\mathrel{} m \in \mathbb{N}_{>n} 
            \right\}$}] at (6,0){}; 

        \fill[magenta!30] 
            (-2.98,2) -- (-2.98,1) -- 
            (0.3,1) -- (0.3,0.02) -- 
            (2.98,0.02) -- (2.98,1) -- 
            (0,1) -- (0,2); 

        \draw[-][very thick] (-3,2) -- (3,2); 
        \node [label={$Q$}] at (0,2){}; 

        \draw[-][very thick] (-3,1) -- (3,1); 
        \draw[-][very thick] (0,2) -- (0,1); 
        \node [label={$D[\pi^{\infty}]$}] at (-1,1){}; 
        \node [label={$\widehat{D}$}] at (1,1){}; 

        \draw[-][very thick] (-1.7,1) -- (-1.7,0); 
        \draw[-][very thick] (-1.1,1) -- (-1.1,0); 
        \draw[-][very thick] (0.3,1) -- (0.3,0); 
        \draw[-][very thick] (2.1,1) -- (2.1,0); 
        \node [label={$D/D\pi$}] at (-2.3,0){}; 
        \node [label={$\cdots$}] at (-1.35,0){}; 
        \node [label={$D/D\pi^{n}$}] at (-0.4,0){}; 
        \node [label={$D/D\pi^{n+1}$}] at (1.2,0){}; 
        \node [label={$\cdots$}] at (2.55,0){}; 
    \end{tikzpicture}
\end{center}
\vspace{\intextsep}
the opens~\eqref{eq:open-basis-completion} look like 
\vspace{\intextsep}
\begin{center}
    \begin{tikzpicture}
        \draw[-][very thick] (-3,0) -- (3,0); 
        \draw[-][very thick] (3,0) -- (3,3); 
        \draw[-][very thick] (3,3) -- (-3,3); 
        \draw[-][very thick] (-3,3) -- (-3,0); 
        \node [label={$\mathrm{Zg}(D)$}] at (-4,2){}; 
        \node [label={$\left\{ \widehat{D} \right\} \cup 
            \left\{ \frac{D}{D\pi^m} \mathrel{}\middle|\mathrel{} m \in \mathbb{N}_{>n} 
            \right\}$}] at (5.7,0){}; 

        \fill[magenta!30] 
            (0,2) -- (0,1) -- 
            (0.3,1) -- (0.3,0.02) -- 
            (2.98,0.02) -- (2.98,2); 

        \draw[-][very thick] (-3,2) -- (3,2); 
        \node [label={$Q$}] at (0,2){}; 

        \draw[-][very thick] (-3,1) -- (3,1); 
        \draw[-][very thick] (0,2) -- (0,1); 
        \node [label={$D[\pi^{\infty}]$}] at (-1,1){}; 
        \node [label={$\widehat{D}$}] at (1,1){}; 

        \draw[-][very thick] (-1.7,1) -- (-1.7,0); 
        \draw[-][very thick] (-1.1,1) -- (-1.1,0); 
        \draw[-][very thick] (0.3,1) -- (0.3,0); 
        \draw[-][very thick] (2.1,1) -- (2.1,0); 
        \node [label={$D/D\pi$}] at (-2.3,0){}; 
        \node [label={$\cdots$}] at (-1.35,0){}; 
        \node [label={$D/D\pi^{n}$}] at (-0.4,0){}; 
        \node [label={$D/D\pi^{n+1}$}] at (1.2,0){}; 
        \node [label={$\cdots$}] at (2.55,0){}; 
    \end{tikzpicture}
\end{center}
\vspace{\intextsep}
and for each $n \in \mathbb{N}_{>0}$ the 
opens~\eqref{eq:open-basis-fractions} look like 
\vspace{\intextsep}
\begin{center}
    \begin{tikzpicture}
        \draw[-][very thick] (-3,0) -- (3,0); 
        \draw[-][very thick] (3,0) -- (3,3); 
        \draw[-][very thick] (3,3) -- (-3,3); 
        \draw[-][very thick] (-3,3) -- (-3,0); 
        \node [label={$\mathrm{Zg}(D)$}] at (-4,2){}; 
        \node [label={$\mathrm{Zg}(D) \setminus
            \left\{ \frac{D}{D\pi^m} \mathrel{}\middle|\mathrel{} 
            1 \leq m \leq n \right\}$}] at (6,0){}; 

        \fill[magenta!30] 
            (-2.98,2.98) -- (-2.98,1) -- 
            (0.3,1) -- (0.3,0.02) -- 
            (2.98,0.02) -- (2.98,2.98); 

        \draw[-][very thick] (-3,2) -- (3,2); 
        \node [label={$Q$}] at (0,2){}; 

        \draw[-][very thick] (-3,1) -- (3,1); 
        \draw[-][very thick] (0,2) -- (0,1); 
        \node [label={$D[\pi^{\infty}]$}] at (-1,1){}; 
        \node [label={$\widehat{D}$}] at (1,1){}; 

        \draw[-][very thick] (-1.7,1) -- (-1.7,0); 
        \draw[-][very thick] (-1.1,1) -- (-1.1,0); 
        \draw[-][very thick] (0.3,1) -- (0.3,0); 
        \draw[-][very thick] (2.1,1) -- (2.1,0); 
        \node [label={$D/D\pi$}] at (-2.3,0){}; 
        \node [label={$\cdots$}] at (-1.35,0){}; 
        \node [label={$D/D\pi^{n}$}] at (-0.4,0){}; 
        \node [label={$D/D\pi^{n+1}$}] at (1.2,0){}; 
        \node [label={$\cdots$}] at (2.55,0){}; 
    \end{tikzpicture}
    . 
\end{center}

\begin{coro}[\cite{ziegler}*{Theorem 4.9} and~\cite{prest}*{Corollary 5.1.23}]
    \label{coro:zg-compact}
    The Ziegler spectrum of $D$ is quasi-compact.
\end{coro}

\begin{proof}
    Let $C = \{ U_{i} \}_{i \in I}$ be an open cover of $\mathrm{Zg}(D)$. 
    If $\mathrm{Zg}(D) \in C$, we are done, so suppose $\mathrm{Zg}(D) \notin C$. 
    Since $C$ covers $Q$, it contains an open set $U_0 \ni Q$. Thus $U_0$ 
    contains an open neighborhood of the 
    form~\eqref{eq:open-basis-fractions}, say 
    $\mathrm{Zg}(D) \setminus \left\{ D/D\pi^m \mathrel{}\middle|\mathrel{} 
    1 \leq m \leq n \right\}$ for a fixed $n \in \mathbb{N}_{>0}$. 
    Thus $U_0$ covers all $\mathrm{Zg}(D)$ 
    except some of $D/D\pi, \dots, D/D\pi^n$. 
    Since $C$ covers these points, for each $m = 1,\dots,n$ there must be 
    an open set $U_{i_{m}} \in C$ such that 
    $D/D\pi^m \in U_{i_{m}}$. Then $\{ U_0, U_{i_{1}}, \dots, U_{i_{n}} \}$ 
    is a finite subcover of $C$. 
\end{proof}

\section*{Declaration of generative artificial intelligence use}
\label{sec:ai}

This note is entirely human-generated. 

\section*{Acknowledgments}

This note is an expanded and thoroughly revised version of the talk given by the 
author in Ivo Herzog's minicourse ``Pure injectives and the Ziegler spectrum'' 
of the University of Stuttgart winter school 
``Large Modules and Endofiniteness'' in February 2025. 
The author would like to thank the organizers of the event, 
Rosanna Laking, Frederik Marks, and Kaveh Mousavand, for inviting them. 
The author would like to thank Ivo Herzog for introducing them to the 
subject, as well as for generously volunteering their time to help them. 
The author would like to thank Kevin Schlegel for useful feedback, 
as well as for suggesting presenting the topology of the Ziegler spectrum 
via positive primitive conditions. 
This note would not have been possible without them. 
The author would also like to thank the anonymous referee for their valuable 
feedback, which improved this note. 
The author was partially supported by JSPS KAKENHI grant JP25K17242. 


\bibliography{ref_ziegler-dvr}

\end{document}